\documentclass[11pt,a4paper]{article}
\usepackage[T1]{fontenc}
\usepackage[utf8]{inputenc}
\usepackage{lmodern}
\usepackage[margin=25mm,headheight=14pt]{geometry}
\usepackage{amsmath,amssymb,amsthm,mathtools}
\usepackage{enumitem,microtype,needspace}
\usepackage{etoolbox}
\usepackage[colorlinks=true,linkcolor=blue,citecolor=blue,urlcolor=blue]{hyperref}
\hypersetup{pdftitle={A quadratic binding function for (P5,C5)-free graphs}}
\newtheorem{theorem}{Theorem}[section]
\newtheorem{lemma}[theorem]{Lemma}
\newtheorem{conjecture}{Conjecture}[section]

\newtheorem{observation}{Observation}[section]
\newtheorem{claim}{Claim}[section]
\BeforeBeginEnvironment{claim}{\Needspace{5\baselineskip}}
\BeforeBeginEnvironment{lemma}{\Needspace{5\baselineskip}}
\numberwithin{equation}{section}
\newcommand{\cl}{\omega}
\newcommand{\ch}{\chi}

\setlist[enumerate]{topsep=4pt,itemsep=3pt,parsep=0pt,leftmargin=2em}
\allowdisplaybreaks[2]
\title{A quadratic binding function for $(P_5,C_5)$-free graphs}
\author{Ran Chen$^{1,}$\footnote{Email: nnuchen@foxmail.com.}, \; Di Wu$^{2,}$\footnote{Email: diwu@njit.edu.cn. Supported by NSFC 12601670.}, \; Baogang Xu$^{1,}$\footnote{Email: baogxu@njnu.edu.cn or baogxu@hotmail.com. Supported by 2024YFA1013902.}\\\\
	\small $^1$Institute of Mathematics, School of Mathematical Sciences\\
	\small Nanjing Normal University, 1 Wenyuan Road, Nanjing, 210023, China\\
	\small $^2$Department of Mathematics and Physics\\
	\small Nanjing Institute of Technology, Nanjing 211167, China
}
\date{\vspace{-1em}}
\begin{document}
\maketitle
\begin{abstract}
Let $P_5$ and $C_5$ denote the path and the cycle on 5 vertices, respectively. For a graph $G$, let $\chi(G)$ and $\omega(G)$ denote its chromatic number and clique number. In this paper, we prove that every $(P_5,C_5)$-free graph $G$ satisfies $\chi(G)\leq\omega(G)^2$. In fact, we prove a stronger result for weighted colorings. Let $w:V(G)\to\mathbb Z_{\geq0}$ be a weight function. A weighted-$w$-coloring of $G$ assigns a set of $w(v)$ colors to each vertex $v$ such that adjacent vertices receive disjoint sets of colors. Let $\chi_w(G)$ denote the minimum total number of distinct colors required in such a coloring, and let $L(G,w)=\max\{\sum_{v\in Q}\sqrt{w(v)}:~\mbox{$Q$ is a clique of $G$}\}$. We prove that every $(P_5,C_5)$-free graph $G$ satisfies $\chi_w(G)\leq L(G,w)^2$.

\begin{flushleft}

\end{flushleft}
\end{abstract}

\section{Introduction}\label{sec:intro}

All graphs considered in this paper are finite and simple. Let $G$ be a graph. A {\em clique} (resp. {\em stable set}) in $G$ is a set of pairwise adjacent (resp. nonadjacent) vertices. The {\em clique number} $\cl(G)$ is the maximum size of a clique in $G$, and the {\em chromatic number} $\ch(G)$ is the minimum number of colors required to color its vertices such that adjacent vertices receive different colors. We use $P_t$ and $C_t$ to denote a {\em path} and a {\em cycle} on $t$ vertices, respectively. Let $\mathcal H$ be a family of graphs. We say that $G$ is $\mathcal H$-free if it contains no induced subgraph isomorphic to a member of $\mathcal H$. If $\mathcal H=\{H\}$, then we simply say that $G$ is $H$-free.

For $X\subseteq V(G)$, let $G[X]$ denote the subgraph of $G$ induced by $X$, and write $\ch(X)=\ch(G[X])$ and $\cl(X)=\cl(G[X])$. For distinct vertices $x,y\in V(G)$, we write $x\sim y$ if they are adjacent and $x\not\sim y$ otherwise. Let $X,Y$ be two disjoint subsets of $V(G)$. We say that $X$ is \emph{complete} to $Y$ if $x\sim y$ for every $x\in X$ and $y\in Y$, and \emph{anticomplete} to $Y$ if $x\not\sim y$ for every $x\in X$ and $y\in Y$. The sets $X$ and $Y$ are \emph{pure} to each other if they are complete or anticomplete to each other. For $v\in V(G)\setminus X$, we say that $v$ is complete, anticomplete, or pure to $X$ if $\{v\}$ has the corresponding property. We say that a vertex $x$ is \emph{mixed} on $X$ if it is neither complete nor anticomplete to $X$. Let $N_G(v)=\{x\;|\; x\in V(G), x\sim v\}$ and $d_G(v)=|N_G(v)|$. Let $N_G(X)=(\cup_{x\in X} N_G(x))\setminus X$, and let $N_Y(X)=Y\cap N_G(X)$ for $Y\subseteq V(G)$. When there is no risk of confusion, we omit the subscript $G$. Let $\delta(G)$ denote the minimum degree of $G$. For $X\subset V(G)$ and $v\in V(G)$, let $N_X(v)=N_G(v)\cap X$, and let $M_X(v)=(V(G)\setminus(\{v\}\cup N_G(v)))\cap X$. For $S,T\subseteq V(G)$, let $M_G(S)=V(G)\setminus(S\cup N_G(S))$, and $M_T(S)=T\cap M_G(S)$. We say that a set $U\subseteq V(G)$ is connected if $G[U]$ is connected. We write $G-U=G[V(G)\setminus U]$. For disjoint sets $S,T\subseteq V(G)$, we call $(S,T)$ a \emph{complete pair} if $S$ is complete to $T$, and an \emph{anticomplete pair} if $S$ is anticomplete to $T$.
A {\em connected complete pair} (resp. {\em connected anticomplete pair}) is a pair in which both parts are connected.

A \emph{hole} is an induced cycle of length at least 4, and an \emph{odd hole} is a hole of odd length. An \emph{antihole} is the complement of a hole. Clearly, $\ch(G)\geq\cl(G)$ for every graph $G$. However, the chromatic number cannot in general be bounded by a function of the clique number. A family of graphs ${\cal G}$ is {\em $\chi$-bounded}~\cite{Gy75} if there exists a function $f$ such that $\chi(G) \leq f(\omega(G))$ holds for all induced subgraphs $G$ of graphs in ${\cal G}$, and such a function $f$ is called a {\em binding function} of $\mathcal G$. If $f$ can be chosen to be a polynomial, then $\mathcal G$ is said to be {\em polynomially $\ch$-bounded}. A graph $G$ is {\em perfect} if $\ch(H)=\cl(H)$ for every induced subgraph $H$ of $G$. Thus perfect graphs admit the binding function $f(x)=x$.

The study of binding functions for graphs with forbidden induced subgraphs has attracted much attention. Gy\'arf\'as~\cite{Gyarfas} and Sumner~\cite{Sumner} independently conjectured that, for every tree $T$, the class of $T$-free graphs is $\ch$-bounded. Gy\'arf\'as~\cite{Gyarfas} proved this conjecture for paths by showing that every $P_t$-free graph $G$ with $t\geq4$ satisfies $\ch(G)\leq(t-1)^{\cl(G)-1}$. Gravier, Ho\'ang, and Maffray~\cite{GHM} improved this bound to $(t-2)^{\cl(G)-1}$. A natural question is whether these exponential bounds can be replaced by polynomial bounds. The following conjecture is the polynomial Gy\'arf\'as-Sumner conjecture (see \cite{SSS0}).

\begin{conjecture}\label{conj-1}
	Let $H$ be a tree. Then the class of $H$-free graphs is polynomially $\chi$-bounded.
\end{conjecture}

Since $P_4$-free graphs are perfect, $P_5$-free graphs form the first nontrivial case of this question. Esperet, Lemoine, Maffray, and Morel~\cite{ELMM} proved that every $P_5$-free graph $G$ with $\cl(G)\geq3$ satisfies $\ch(G)\leq5\cdot3^{\cl(G)-3}$, and the bound is sharp when $\cl(G)=3$. Scott, Seymour, and Spirkl~\cite{SSS1} proved that the class of double star-free graphs is polynomially $\chi$-bounded, where a double star is a tree with two internal vertices. Thus, for any tree $H$ which contains no $P_5$ as an induced subgraph, the class of $H$-free graphs is polynomially $\chi$-bounded. Therefore, it is interesting to determine whether the class of $P_5$-free graphs is polynomially $\chi$-bounded or not. Scott, Seymour, and Spirkl~\cite{SSS} subsequently obtained the bound $\ch(G)\leq\cl(G)^{\log_2\cl(G)}$ for $\cl(G)\geq3$. Recently, Nguyen \cite{N-1} proved that there exists $d\geq1$ such that every $P_5$-free graph $G$ with clique number $w\geq3$ satisfies $\chi(G)\leq w^{d\log w/\log\log w}$, and later Nguyen~\cite{Nguyen} proved that there exists a constant $d$ such that $\ch(G)\leq\cl(G)^d$ for every $P_5$-free graph $G$, establishing polynomial $\ch$-boundedness of this class. The following conjecture of Choudum, Karthick, and Shalu~\cite{CKS} asks for a stronger bound.

\begin{conjecture}\label{conj:quadratic}
	There exists a constant $c>0$ such that every $P_5$-free graph $G$ satisfies $\ch(G)\leq c\,\cl(G)^2$.
\end{conjecture}

This conjecture motivates the search for polynomial binding functions of small degree for $P_5$-free graphs and their subclasses. Quadratic bounds have been obtained under several additional forbidden induced subgraph conditions. Fouquet, Giakoumakis, Maire, and Thuillier~\cite{FGMT} proved that $\ch(G)\leq\binom{\cl(G)+1}{2}$ if $G$ is $(P_5,\overline{P_5})$-free, where $\overline{P_5}$ denotes the complement of $P_5$. Chudnovsky and Sivaraman~\cite{CS} obtained the same bound for $(P_5,\mathrm{bull})$-free graphs, where a bull consists of a triangle with two disjoint pendant edges. Further results on polynomial bounds for subclasses of $P_5$-free graphs were obtained by Dong, Xu, and Xu~\cite{DXX}.

In this paper, we consider $(P_5,C_5)$-free graphs. We say that a graph is {\em short-holed} if every hole in it has length four. It is certain that every $(P_5,C_5)$-free graph is short-holed. It is well known that every short-holed graph $G$ satisfies $\chi(G)\leq 10^{20}2^{\omega(G)^2}$ (see~\cite{SS-survey}). Scott and Seymour \cite{SS-survey} conjectured that $\chi(G)\leq\omega(G)^2$ for all short-holed graphs (even for all odd-hole-free graphs) $G$. The class of $(P_5,C_5)$-free graphs is a proper subclass of the class of short-holed graphs. Thus studying the chromatic number of $(P_5,C_5)$-free graphs may help us obtain better bounds for short-holed graphs and odd-hole-free graphs.

The absence of odd holes does not force perfection. By the Strong Perfect Graph Theorem~\cite{SPGT}, a graph is perfect if and only if it contains neither an odd hole nor an odd antihole. A $(P_5,C_5)$-free graph may still contain an odd antihole of length at least 7. For example, $\overline{C_7}$ is $(P_5,C_5)$-free and satisfies $\ch(\overline{C_7})=4$ and $\cl(\overline{C_7})=3$. Therefore, determining a small-degree polynomial binding function for $(P_5,C_5)$-free graphs is of interest both as a special case of Conjecture~\ref{conj:quadratic} and as a coloring problem for a natural subclass of odd-hole-free graphs.

Brause, Gei{\ss}er, and Schiermeyer~\cite[Lemma~1]{BGS} showed that the class of $(P_5,C_5)$-free graphs does not admit a linear binding function. Chudnovsky and Sivaraman~\cite{CS} proved that every $(P_5,C_5)$-free graph $G$ satisfies $\ch(G)\leq2^{\cl(G)-1}$. Scott, Seymour, and Spirkl~\cite{SSS} presented a quasipolynomial binding function for $P_5$-free graphs. Despite the additional restriction on induced cycles, the existence of a polynomial binding function for this class remained open until the work of Nguyen~\cite{Nguyen}, in which he proved that $P_5$-free graphs are polynomially $\chi$-bounded. Using his chromatic density framework, Nguyen proved that $\ch(G)\leq\cl(G)^{40}$ for every $(P_5,C_5)$-free graph $G$. Lan and Zhong~\cite{LanZhong} subsequently improved this bound to $\cl(G)^{24}$ by optimizing the cutset decomposition and density-increment arguments.

In 2020, Sivaraman~\cite[Problem~9]{Sivaraman2020} proposed the following conjecture in his talk at the Banff workshop \emph{New Perspectives in Colouring and Structure}.

\begin{conjecture}[\cite{Sivaraman2020}, Problem~9]\label{P-sivaraman}
Every $(P_5,C_5)$-free graph $G$ satisfies $\chi(G)\leq\omega(G)^2$.
\end{conjecture}

In this paper, we confirm this conjecture and prove the following theorem.

\begin{theorem}\label{T-main}
Every $(P_5,C_5)$-free graph $G$ satisfies $\chi(G)\leq\omega(G)^2$.
\end{theorem}

Theorem~\ref{T-main} proves Conjecture~\ref{P-sivaraman} and improves the exponent in the bound of Lan and Zhong from $24$ to $2$. In fact, we prove the following stronger result. Let $w:V(G)\to\mathbb Z_{\geq0}$ be a weight function. A \emph{weighted-$w$-coloring} of $G$ assigns to each vertex $v\in V(G)$ a set $\phi(v)$ of colors such that $|\phi(v)|=w(v)$ for every $v\in V(G)$ and $\phi(x)\cap \phi(y)=\emptyset$ for every $xy\in E(G)$. Let $\chi_w(G)$ denote the minimum number of colors in $\bigcup_{v\in V(G)}\phi(v)$ required in such a coloring. Let $\mathcal Q(G)$ denote the family of cliques of $G$, and let $L(G,w)=\max\{\sum_{x\in Q}\sqrt{w(x)}:Q\in\mathcal Q(G)\}$.
We allow the empty clique, whose sum is zero.

\begin{theorem}\label{T-weighted}
Let $G$ be a $(P_5,C_5)$-free graph and let $w:V(G)\to\mathbb Z_{\geq0}$. Then $\chi_w(G)\leq L(G,w)^2$.
\end{theorem}

If $w(v)=1$ for every $v\in V(G)$, we have $\chi_w(G)=\chi(G)$ and $L(G,w)=\omega(G)$. Thus Theorem~\ref{T-main} follows immediately from Theorem~\ref{T-weighted}.

We briefly compare our proof with Nguyen's proof of the bound $\omega(G)^{40}$~\cite[Section~5]{Nguyen}. Nguyen first uses anticomplete pairs to find either a suitable complete pair or an induced subgraph of large chromatic number in which the nonneighbors of each vertex have small chromatic number. In the latter case, he studies the edges between the neighbors and nonneighbors of a vertex to find several disjoint sets whose clique numbers have sum at most the clique number of the graph, or a subgraph in which the nonneighbors of each vertex have even smaller chromatic number relative to the whole subgraph. By repeating this argument, he finds disjoint sets of sufficiently large chromatic number with the above bound on the sum of their clique numbers. These sets, or the complete pair found earlier, give the desired bound by induction.

Like Nguyen, we use the restrictions on the edges between the neighbors and nonneighbors of a vertex in a $(P_5,C_5)$-free graph. We also use complete and anticomplete pairs to relate the chromatic number of a set to that of the whole graph. Instead of repeatedly passing to smaller and denser subgraphs, we choose a vertex whose set of nonneighbors has maximum weighted chromatic number and show that a large part of the graph can be colored using the colors on this set (Lemmas~\ref{L-large}, \ref{L-pair} and \ref{L-absorption}). The main new idea is to replace certain homogeneous sets of nonneighbors by single vertices, reserve colors for these vertices using a clique in the remaining part of the graph, and reduce their weights accordingly (Lemma~\ref{L-allocation}). We then apply the minimality of the counterexample to the smaller graph with the reduced weights and use the integrality of the number of colors to obtain the quadratic bound.

In Section~\ref{sec:counterexample}, we fix a minimum counterexample and record its basic properties. Section~\ref{sec:proof} is devoted to the proof of Theorem~\ref{T-weighted}.

\section{Fixing a minimum counterexample}\label{sec:counterexample}

We first give some further notation used in the proof. For a graph $H$, a weight function $w$ on $V(H)$ and $U\subseteq V(H)$, let $w|_U$ denote the restriction of $w$ to $U$. We write $\chi_w(U)=\chi_{w|_U}(H[U])$ and $L(U,w)=L(H[U],w|_U)$. In what follows, we omit the restriction in the notation when there is no ambiguity.

\begin{observation}\label{L-zero}
Let $H$ be a graph, $w:V(H)\to\mathbb Z_{\geq0}$, and $U=\{x\in V(H):w(x)>0\}$. Then $\chi_w(H)=\chi_w(U)$ and $L(H,w)=L(U,w)$.
\end{observation}

Assume that Theorem~\ref{T-weighted} is false. Choose a counterexample $(G,w)$ with the minimum number of vertices among all $(P_5,C_5)$-free graphs with nonnegative integer weights. Let $W=\sum_{x\in V(G)}w(x)$. Thus every $(P_5,C_5)$-free graph $H$ with $|V(H)|<|V(G)|$ satisfies $\chi_{w'}(H)\leq L(H,w')^2$ for every $w':V(H)\to\mathbb Z_{\geq0}$. Clearly, $G$ is connected. By Observation~\ref{L-zero} and the choice of $(G,w)$, $w(x)\geq1$ for each $x\in V(G)$. If $|V(G)|\leq1$, then $\chi_w(G)=L(G,w)^2$, so $|V(G)|\geq2$. For $U\subseteq V(G)$, let
\begin{equation}\label{e-1}
	\mbox{$\chi=\chi_w(G)$, $\qquad$ $\mu(U)=\frac{\chi_w(U)}{\chi}$, $\qquad$ $\sigma(U)=\frac{L(U,w)}{\sqrt\chi}$.}
\end{equation}

For an induced subgraph $H$ of $G$, we write $\mu(H)=\mu(V(H))$ and $\sigma(H)=\sigma(V(H))$. Since $(G,w)$ is a minimum counterexample, we have $\mu(G)=1$, $\sigma(G)<1$, and $\mu(U)\leq\sigma(U)^2$ for every $U\subsetneq V(G)$.

\begin{observation}\label{L-zero2}
	Let $U_1,\ldots,U_k\subseteq V(G)$ be pairwise disjoint. Then $\mu(\bigcup_{i=1}^kU_i)\leq\sum_{i=1}^{k}\mu(U_i)$ and $\sigma(\bigcup_{i=1}^k U_i)\leq\sum_{i=1}^k\sigma(U_i)$. If these sets are pairwise complete, then $\mu(\bigcup_{i=1}^k U_i)=\sum_{i=1}^k\mu(U_i)$, $\sigma(\bigcup_{i=1}^k U_i)=\sum_{i=1}^k\sigma(U_i)$. Moreover, if these sets are pairwise complete and each $U_i$ is a proper subset of $V(G)$, then $\sum_{i=1}^k\sqrt{\mu(U_i)}\leq\sum_{i=1}^k\sigma(U_i)<1$. If these sets are pairwise anticomplete, then $\mu(\bigcup_{i=1}^k U_i)=\max_{1\leq i\leq k}\mu(U_i)$ and $\sigma(\bigcup_{i=1}^k U_i)=\max_{1\leq i\leq k}\sigma(U_i)$.
\end{observation}

 For $0\leq r\leq1$, let $\Phi(r)=(1-\sqrt r)^2$. Then $\Phi$ is strictly decreasing on $[0,1]$.

 \begin{observation}\label{L-zeor3}
 	If $(U,V)$ is a complete pair in $G$ and $\mu(V)\geq r$ for some $0<r<1$, then $\mu(U)<\Phi(r)$.
 \end{observation}
 \begin{proof}
 	If $U=\emptyset$, then $\mu(U)=0<\Phi(r)$. Otherwise, $U$ and $V$ are proper subsets of $V(G)$, and by Observation~\ref{L-zero2}, $\sqrt{\mu(U)}+\sqrt{\mu(V)}\leq\sigma(U)+\sigma(V)=\sigma(U\cup V)\leq\sigma(G)<1$. Hence $\sqrt{\mu(U)}<1-\sqrt{\mu(V)}\leq1-\sqrt r$, and thus $\mu(U)<(1-\sqrt r)^2=\Phi(r)$.
 \end{proof}

\section{Proof of Theorem~\ref{T-weighted}}\label{sec:proof}

In this section, we will prove Theorem~\ref{T-weighted}. We will use the following result of Chudnovsky and Sivaraman.

\begin{lemma}[\cite{CS}, Corollary~2.1]\label{L-exp}
Every $(P_5,C_5)$-free graph $H$ satisfies $\chi(H)\leq 2^{\omega(H)-1}$.
\end{lemma}

\begin{lemma}\label{L-layers}
Let $H$ be a graph with $|V(H)|\geq1$ and $w_1:V(H)\to\mathbb Z_{\geq0}$. For each positive integer $i$, let $H_i=H[\{x\in V(H):w_1(x)\geq i\}]$ and let $k_i$ be a positive integer with $\chi(H_i)\leq k_i$. Then $\chi_{w_1}(H)\leq\max\Bigl\{\{w_1(x):x\in V(H)\}
\cup\{a-b+\sum_{i=1}^b k_i:\ xy\in E(H),\ a=w_1(x)\geq b=w_1(y)\}\Bigr\}.$
\end{lemma}
\begin{proof}
Let $R$ denote the right-hand side of the inequality in Lemma~\ref{L-layers}. We prove $\chi_{w_1}(H)\leq R$ by induction on $W_1=\sum_{x\in V(H)}w_1(x)$. If $W_1=0$, then $\chi_{w_1}(H)=0=R$. Assume that $W_1\geq1$ and that the lemma holds whenever the sum of the weights is less than $W_1$.

Let $H^+=H_1$ and $Z=\{x\in V(H^+):N_{H^+}(x)=\emptyset\}$. Let $H'=H^+-Z$. Then $\chi(H')\leq \chi(H_1)\leq k_1$. By Observation~\ref{L-zero} and since $Z$ is anticomplete to $V(H')$ in $H^+$ and $Z$ is stable in $H^+$, $\chi_{w_1}(H)=\max(\{\chi_{w_1}(H')\}\cup\{w_1(x):x\in Z\})$. If $V(H')=\emptyset$, then $\chi_{w_1}(H)\leq R$. Suppose $V(H')\ne\emptyset$. It is certain that each vertex of $H'$ belongs to an edge of $H'$.

For $x\in V(H')$, let $w'_1(x)=w_1(x)-1$. Then $\sum_{x\in V(H')}w'_1(x)=\sum_{x\in V(H')}w_1(x)-|V(H')|<W_1$. For each $i\geq1$, the graph $H'[\{x\in V(H'):w'_1(x)\geq i\}]$ is exactly the graph $H'[\{x\in V(H'):w_1(x)\geq i+1\}]$; it is an induced subgraph of $H_{i+1}$ and hence is $k_{i+1}$-colorable. We apply the induction hypothesis to $H'$ with weights $w'_1$ and the sequence $(k_{i+1})_{i\geq1}$.

Let $xy\in E(H')$ with $a=w_1(x)\geq b=w_1(y)\geq1$. We have $(a-1)-(b-1)+\sum_{i=1}^{b-1}k_{i+1}=a-b+\sum_{i=1}^b k_i-k_1\leq R-k_1$. So, by induction, $\chi_{w'_1}(H')\leq R-k_1$. Therefore $\chi_{w_1}(H')\leq\chi_{w'_1}(H')+\chi(H')\leq\chi_{w'_1}(H')+k_1\leq R$. Hence $\chi_{w_1}(H)\leq R$. This proves the lemma.
\end{proof}

\begin{lemma}\label{L-small}
Let $H$ be a $(P_5,C_5)$-free graph and $w_1:V(H)\to\mathbb Z_{\geq0}$. If $L(H,w_1)<5$, then $\chi_{w_1}(H)\leq L(H,w_1)^2$.
\end{lemma}

\begin{proof}
We may assume $|V(H)|\geq 1$. By Observation~\ref{L-zero}, we may assume $w_1(x)\geq1$ for all $x\in V(H)$. Let $L=L(H,w_1)$, and for each positive integer $i$, let $H_i$ be as in Lemma~\ref{L-layers}. For every $i$ and for every $Q\in\mathcal Q(H_i)$, we have $|Q|\sqrt i\leq\sum_{x\in Q}\sqrt{w_1(x)}\leq L$. Thus $\omega(H_i)\leq\lfloor L/\sqrt i\rfloor$.

If $L<4$, then $\omega(H_i)\leq3$ for each $i\geq1$. By Lemma~\ref{L-exp}, $\chi(H_i)\leq4$, so we take $k_i=4$ for all $i$ in Lemma~\ref{L-layers}. For every edge $xy$ with $a=w_1(x)\geq b=w_1(y)$, we have $a-b+\sum_{i=1}^b k_i=a+3b$. Since $a\geq b$, $a+3b\leq(\sqrt a+\sqrt b)^2\leq L^2$. Hence Lemma~\ref{L-layers} gives $\chi_{w_1}(H)\leq L^2$.

Suppose $4\leq L<5$. Then $\omega(H_1)\leq4$, $\omega(H_2)\leq3$ and $\omega(H_i)\leq2$ for $i\geq3$. If $L<3\sqrt2$, then $\omega(H_2)\leq2$. By Lemma~\ref{L-exp}, we may take $k_1=8$ and $k_i=2$ for $i\geq3$. We take $k_2=4$ when $L\geq3\sqrt2$ and $k_2=2$ when $L<3\sqrt2$. Hence $\chi(H_i)\le k_i$ for each $i$. Let $xy\in E(H)$ with $a=w_1(x)\geq b=w_1(y)\geq1$. Then $a-b+\sum_{i=1}^b k_i=a-b+(8+4)+\sum_{i=3}^b 2=a+b+8$ if $b\geq2$ and $L\geq3\sqrt2$, and $a-b+\sum_{i=1}^b k_i=a+b+6$ otherwise. Let $\beta=\sqrt b$. Clearly, $\sqrt a+\beta\leq L$, and so $1\leq\beta\leq L/2$. We have $L^2-a-b\geq L^2-(L-\beta)^2-\beta^2=2\beta(L-\beta)$. The function $f(x)=x(L-x)$ is increasing on $[0,L/2]$. Thus $2\beta(L-\beta)\geq2(L-1)\geq6$; this implies $a+b+6\leq L^2$. If $b\geq2$ and $L\geq3\sqrt2$, then $\beta\geq\sqrt2$ and $2\beta(L-\beta)\geq2\sqrt2(L-\sqrt2)\geq8$. In both cases, $a-b+\sum_{i=1}^b k_i\leq L^2$. For every $x\in V(H)$, $w_1(x)\leq L^2$ since $\{x\}$ is a clique. By Lemma~\ref{L-layers}, $\chi_{w_1}(H)\leq L^2$.
\end{proof}

By Lemma~\ref{L-small}, $L(G,w)\geq5$. Since $(G,w)$ is a counterexample, $\chi>L(G,w)^2\geq25$. For a graph $H$, we call a nonempty set $D\subseteq V(H)$ a \emph{homogeneous set} of $H$ if every vertex in $V(H)\setminus D$ is pure to $D$. Unlike the convention that requires a homogeneous set to have at least two vertices and to be a proper subset of $V(H)$, we allow $|D|=1$ and $D=V(H)$. We say that two sets are {\em comparable} if one is contained in the other.


\begin{lemma}[\cite{Nguyen}, Lemma 2.7]\label{L-mixed}
Let $H$ be a $P_5$-free graph. If $abx$ is an induced path in $H$ and $D\subseteq V(H)\setminus\{a,b,x\}$ is connected and anticomplete to $\{a,b\}$, then $x$ is pure to $D$. If $(D,E)$ is a connected anticomplete pair in $H$, then no vertex in $V(H)\setminus(D\cup E)$ is mixed on both $D$ and $E$.
\end{lemma}

For a graph $H$, let $\mathcal C(H)$ be the family of vertex sets of components in $H$ (each member of ${\cal C}(H)$ is the vertex set of a component of $H$), and let $\overline H$ denote the complement of $H$.

\begin{lemma}\label{L-comparison}
Let $H$ be a $(P_5,C_5)$-free graph, let $\{x_0\},S,T\subseteq V(H)$ be pairwise disjoint with $x_0$ complete to $S$ and anticomplete to $T$, and let $x, y\in S$ with $x\not\sim y$. Then $M_T(x)$ and $M_T(y)$ are comparable, and $M_T(y)$ is anticomplete to $M_T(x)\setminus M_T(y)$ if $M_T(y)\subseteq M_T(x)$. Moreover, for every $x\in S$ and every $D\in\mathcal C(H[M_T(x)])$, $D$ is a homogeneous set of $H[T]$.
\end{lemma}
\begin{proof}
Suppose $M_T(x)$ and $M_T(y)$ are not comparable. Choose $d\in M_T(y)\setminus M_T(x)$ and $c\in M_T(x)\setminus M_T(y)$. Thus $d\sim x$, $d\not\sim y$, $c\sim y$ and $c\not\sim x$. Then $\{d,x,x_0,y,c\}$ induces a $P_5$ if $d\not\sim c$, and a $C_5$ otherwise. So $M_T(x)$ and $M_T(y)$ are comparable.

Suppose $d\sim c$ for some $d\in M_T(x)\setminus M_T(y)$ and $c\in M_T(y)$. Since $M_T(y)\subseteq M_T(x)$, $x$ is anticomplete to $\{d,c\}$. Also, $y\sim d$ and $y\not\sim c$. Thus $xx_0ydc$ is an induced $P_5$. So the second assertion of the lemma holds.

Let $D\in\mathcal C(H[M_T(x)])$. The set $M_T(x)\setminus D$ is anticomplete to $D$. For every $b\in N_T(x)$, $x_0xb$ is an induced path and $\{x_0,x\}$ is anticomplete to $D$. By Lemma~\ref{L-mixed}, $b$ is pure to $D$. So $D$ is a homogeneous set of $H[T]$.
\end{proof}

\begin{lemma}\label{L-large}
Let $v\in V(G)$ with $\mu(M_G(v))=\max\{\mu(M_G(x)):x\in V(G)\}$. Let $B=M_G(v)$, $t=\mu(B)$, $h=\sqrt t$, and $P=1-\sqrt{2h(1-h)}$. Then $0<t,h,P<1$, $h>(5+\sqrt7)/10$, and $t+(1-h)^2+(1-P)^2=1$. Moreover, for every $A\subseteq N_G(v)$ with $\mu(A)\geq1-t$, $\sigma(A)>\frac{(1-P)^2}{P}$.
\end{lemma}
\begin{proof}
If $G$ is complete, then $\chi_w(G)=\sum_{x\in V(G)}w(x)\leq(\sum_{x\in V(G)}\sqrt{w(x)})^2=L(G,w)^2$, a contradiction. Thus there are two nonadjacent vertices in $G$. Since all weights are positive, the choice of $v$ gives $t>0$. By the minimality of $G$, $t\leq\sigma(B)^2<1$. Hence $0<h<1$, and $0<2h(1-h)=\frac{1-(2h-1)^2}{2}\leq\frac12<1$. In particular, $0<P<1$. From the definition of $P$, we have $t+(1-h)^2+(1-P)^2=h^2+(1-h)^2+2h(1-h)=1$.

Choose $Q\in\mathcal Q(G[B])$ such that $\sum_{x\in Q}\sqrt{w(x)}=L(B,w)$, and let $E=\{x\in N_G(v):x\text{ is complete to }Q\}$. Since $E$ is complete to $Q$, $\sqrt{\mu(E)}+h\leq\sigma(E)+\sigma(B)=\sigma(E)+\sigma(Q)=\sigma(E\cup Q)\leq\sigma(G)<1$ by Observation~\ref{L-zero2}. Consequently, $\mu(E)<(1-h)^2=\Phi(t)$.

For every $x\in N_G(v)\setminus E$, $M_Q(x)$ is a nonempty clique, so there is a unique $K(x)\in\mathcal C(G[M_B(x)])$ with $M_Q(x)\subseteq K(x)$. Let $\mathcal K=\{K(x):x\in N_G(v)\setminus E\}$ and, for each $K\in\mathcal K$, let $S_K=\{x\in N_G(v)\setminus E:K(x)=K\}$. Then $N_G(v)\setminus E=\bigcup_{K\in\mathcal K}S_K$ and $S_K\cap S_{K'}=\emptyset$ for distinct $K,K'\in\mathcal K$.


\begin{claim}\label{C-groups}
For distinct $K,K'\in\mathcal K$, $S_K$ is complete to $S_{K'}$. Moreover, $\mu(S_K)\leq t$ for each $K\in\mathcal K$.
\end{claim}
\begin{proof}
Let $x,y\in N_G(v)\setminus E$ with $x\not\sim y$. By Lemma~\ref{L-comparison}, we may assume $M_B(x)\subseteq M_B(y)$ and that $M_B(x)$ is anticomplete to $M_B(y)\setminus M_B(x)$.
Thus $K(x)\in\mathcal C(G[M_B(y)])$. Since $\emptyset\ne M_Q(x)\subseteq K(x)\cap M_Q(y)$, we have $K(x)=K(y)$. This proves that $S_K$ is complete to $S_{K'}$ for distinct $K,K'\in\mathcal K$. For each $b\in K$, we have $S_K\subseteq M_G(b)$ and hence, by the choice of $v$, $\mu(S_K)\leq\mu(M_G(b))\leq t$.
\end{proof}

\begin{claim}\label{C-large-two-bounds}
$1<t+\Phi(t)+\sum_{K\in\mathcal K}\mu(S_K)$. Also, $1<t+\Phi(t)+\Phi(\mu(S_K))$ for every $K\in\mathcal K$.
\end{claim}
\begin{proof}
 Since $v$ is anticomplete to $B$, by Observation~\ref{L-zero2}, $\mu(B\cup\{v\})=t$. Now $V(G)=(B\cup\{v\})\cup E\cup\bigcup_{K\in\mathcal K}S_K$. Since $\mu(E)<\Phi(t)$, by Claim~\ref{C-groups} and Observation~\ref{L-zero2}, $1=\mu(G)\leq t+\mu(E)+\sum_{K\in\mathcal K}\mu(S_K) <t+\Phi(t)+\sum_{K\in\mathcal K}\mu(S_K)$. This proves the first inequality in Claim~\ref{C-large-two-bounds}.

Let $K\in\mathcal K$. For any $x\in S_K$, $K\in\mathcal C(G[M_B(x)])$. Therefore $N_B(K)\cap M_B(x)=\emptyset$. Thus $S_K$ is complete to $N_B(K)$. Let $R_K=\{v\}\cup M_B(K)\cup S_K$ and $T_K=N_B(K)\cup\bigcup_{K'\in\mathcal K\setminus\{K\}}S_{K'}$. For every $b\in K$, $R_K\subseteq M_G(b)$. By the choice of $v$, $\mu(R_K)\leq t$. Since $K$ is anticomplete to $R_K$ and $K\subseteq B$, $\mu(K\cup R_K)=\max\{\mu(K),\mu(R_K)\}\leq t$. By Claim~\ref{C-groups} and the fact that $S_K$ is complete to $N_B(K)$, $S_K$ is complete to $T_K$. Also, $0<\mu(S_K)\leq t<1$. Observation~\ref{L-zeor3} gives $\mu(T_K)<\Phi(\mu(S_K))$. Since $V(G)=K\cup R_K\cup E\cup T_K$, by Observation~\ref{L-zero2} and $\mu(E)<\Phi(t)$, $1=\mu(G)\leq\mu(K\cup R_K)+\mu(E)+\mu(T_K) <t+\Phi(t)+\Phi(\mu(S_K))$. This proves the second inequality in Claim~\ref{C-large-two-bounds}.
\end{proof}

If $\mathcal K=\emptyset$, then Claim~\ref{C-large-two-bounds} gives $1<t+\Phi(t)=1-2h(1-h)<1$, a contradiction. Thus $\mathcal K\ne\emptyset$. By Claim~\ref{C-groups} and Observation~\ref{L-zero2}, $\sum_{K\in\mathcal K}\sqrt{\mu(S_K)} \leq\sum_{K\in\mathcal K}\sigma(S_K) =\sigma\left(\bigcup_{K\in\mathcal K}S_K\right)<1$. Since $\mu(S_K)\leq t=h^2$ for each $K\in\mathcal K$, we obtain $\sum_{K\in\mathcal K}\mu(S_K) \leq h\sum_{K\in\mathcal K}\sqrt{\mu(S_K)}<h$. Together with the first inequality in Claim~\ref{C-large-two-bounds}, this gives $1<t+\Phi(t)+h=h^2+(1-h)^2+h=1+h(2h-1)$. As $h>0$, we have $h>1/2$.

\begin{claim}\label{C-squares}
Let $a_1,\ldots,a_m\in[0,2/5]$ with $\sum_{i=1}^m a_i\leq1$. Then $\sum_{i=1}^m a_i^2\leq9/25$.
\end{claim}

\begin{proof}
Let $d=1-\sum_{i=1}^m a_i$. If $d>0$, let $n=\lceil5d/2\rceil$ and let $b_i=2/5$ for $1\leq i<n$ and $b_n=d-2(n-1)/5$. Since $n-1<5d/2\leq n$, we have $0<b_n\leq2/5$. Also, $\sum_{i=1}^n b_i=d$. If $d=0$, let $n=0$. Consider the sequence $(c_1,\ldots,c_{m+n})=(a_1,\ldots,a_m,b_1,\ldots,b_n)$. It satisfies $0\leq c_i\leq2/5$ and $\sum_{i=1}^{m+n}c_i=1$. Moreover, $\sum_{i=1}^m a_i^2\leq\sum_{i=1}^{m+n}c_i^2$.

If there exist distinct $i,j$ with $0<c_i\leq c_j<2/5$, let $\varepsilon=\min\{c_i,2/5-c_j\}>0$ and replace $(c_i,c_j)$ by $(c_i-\varepsilon,c_j+\varepsilon)$. Clearly, $0\leq c_i-\varepsilon<c_i\leq c_j<c_j+\varepsilon\leq2/5$ and $(c_i-\varepsilon)+(c_j+\varepsilon)=c_i+c_j$. At least one of $c_i-\varepsilon=0$ and $c_j+\varepsilon=2/5$ holds. Also, $(c_i-\varepsilon)^2+(c_j+\varepsilon)^2-c_i^2-c_j^2 =2\varepsilon(c_j-c_i)+2\varepsilon^2>0$. Thus the sum is unchanged and the sum of squares increases. Repeating this operation finitely many times, we can obtain a sequence $(c'_1,\ldots,c'_{m+n})$ with at most one element, say $c_1'$, which satisfies $0<c_1'<2/5$, such that $\sum_{i=1}^{m+n}c'_i=1$ and $\sum_{i=1}^{m+n}(c'_i)^2\geq\sum_{i=1}^{m+n}c_i^2$.

Exactly two terms of the sequence $(c_1',\ldots,c_{m+n}')$ are equal to $2/5$, exactly one is equal to $1/5$, and all remaining terms are zero. Therefore $\sum_{i=1}^m a_i^2\leq\sum_{i=1}^{m+n}(c'_i)^2 =2\left(\frac25\right)^2+\left(\frac15\right)^2=\frac9{25}$.
\end{proof}

If $\mu(S_K)\leq4/25$ for all $K\in\mathcal K$, then by Claim~\ref{C-squares}, $\sum_{K\in\mathcal K}\mu(S_K)\leq9/25$. By the first inequality in Claim~\ref{C-large-two-bounds}, $1<t+\Phi(t)+9/25$. If $\mu(S_K)>4/25$ for some $K\in\mathcal K$, then $\Phi(\mu(S_K))<\Phi(4/25)=9/25$. By the second inequality in Claim~\ref{C-large-two-bounds}, we again have $1<t+\Phi(t)+9/25$. Hence $16/25<h^2+(1-h)^2=(1+(2h-1)^2)/2$, so $(2h-1)^2>7/25$. Since $h>1/2$, we have $h>(5+\sqrt7)/10$. This proves the bound on $h$ in Lemma~\ref{L-large}.

For every $K\in\mathcal K$, by the second inequality in Claim~\ref{C-large-two-bounds} and the identity $t+(1-h)^2+(1-P)^2=1$, $\Phi(\mu(S_K))>1-t-\Phi(t)=(1-P)^2=\Phi(P^2)$. Since $\Phi$ is strictly decreasing on $[0,1]$, $\mu(S_K)<P^2$.

Let $A\subseteq N_G(v)$ with $\mu(A)\geq1-t$. Since $\mu(E)<\Phi(t)$ and $t+(1-h)^2+(1-P)^2=1$, $\mu(A)-\mu(E)>1-t-\Phi(t)=(1-P)^2$. Since $A=(A\cap E)\cup(\bigcup_{K\in\mathcal K}(A\cap S_K))$, by Observation~\ref{L-zero2}, $\mu(A)\leq\mu(A\cap E)+\sum_{K\in\mathcal K}\mu(A\cap S_K) \leq\mu(E)+\sum_{K\in\mathcal K}\mu(A\cap S_K)$. For every $K\in\mathcal K$, $\mu(A\cap S_K)\leq\mu(S_K)<P^2$, and so $\mu(A\cap S_K)\leq P\sqrt{\mu(A\cap S_K)}\leq P\sigma(A\cap S_K)$. By Claim~\ref{C-groups}, the sets $A\cap S_K$ are pairwise complete. By Observation~\ref{L-zero2}, $(1-P)^2<\mu(A)-\mu(E)\leq\sum_{K\in\mathcal K}\mu(A\cap S_K) \leq P\sum_{K\in\mathcal K}\sigma(A\cap S_K) =P\sigma(A\setminus E)\leq P\sigma(A)$. As $P>0$, we have $\sigma(A)>(1-P)^2/P$.
\end{proof}

Fix $v\in V(G)$ with $\mu(M_G(v))$ maximum, and fix $B,t,h,P$ as in Lemma~\ref{L-large} for the rest of the proof. By Lemma~\ref{L-large}, $h>\frac{5+\sqrt{7}}{10}>\frac{19}{25}$, and $2h-1>\sqrt7/5$. So $(1-P)^2=2h(1-h)=\frac{1-(2h-1)^2}{2}<\frac9{25}$. Since $1-P>0$, it follows that $1-P<3/5$, and thus $P>2/5$. Therefore
\begin{equation}\label{e-2}
	\mbox{$19/25<h<1$ and $2/5<P<1$.}
\end{equation}

For the rest of the proof, let $\eta =\sqrt{(1-h)/(2h)}$. By (\ref{e-2}), $0<\eta ^2=\frac{1-h}{2h}<\frac3{19}<\frac4{25}$. Thus $0<\eta <\frac25$. By the definitions of $\eta $ and $P$, we have $1-h=2h\eta ^2$ and $1-P=\sqrt{2h(1-h)}=2h\eta $. Thus $h-P=(1-P)-(1-h)=2h\eta (1-\eta )>0$. Since $2\eta <4/5<1$, we have $1-P=2h\eta <h$. We have $\frac{1-t}{1-P}=\frac{(1-h)(1+h)}{1-P} =\eta (1+h)<\frac45<\min\{1,2P\}$. Therefore $1-t<1-P$ and $1-t<2P(1-P)$. Thus
\begin{equation}\label{e-3}
	\mbox{ $t>P$, $t>P^2+(1-P)^2$, $0<\eta <\frac25$, $1-h=2h\eta ^2$, and $1-P=2h\eta<h$.}
\end{equation}

\begin{lemma}\label{L-pair}
For every anticomplete pair $(S,T)$ in $G$, we have $\min\{\mu(S),\mu(T)\}<P^2$.
\end{lemma}

\begin{proof}
Suppose that there is an anticomplete pair $(S,T)$ in $G$ with $\mu(S),\mu(T)\geq P^2$. By Observation~\ref{L-zero2}, we may take $S$ and $T$ to be connected. Among all such pairs of connected sets, choose $(S,T)$ with $a=\mu(T)$ maximum. Since $T\subseteq M_G(S)$, we can enlarge $T$ to the component $T'$ of $G[M_G(S)]$ which contains $T$. By the choice of $(S,T)$, $\mu(T')=a$. We continue to denote $T'$ by $T$.

For every $x\in S$, $T\subseteq M_G(x)$, so $a=\mu(T)\leq\mu(M_G(x))\leq t$. Thus $P^2\leq a\leq t$. By (\ref{e-3}), we have $1-h<P\leq\sqrt a\leq h$.
If $\mu(M_G(T))>a$, then there exists $D\in\mathcal C(G[M_G(T)])$ with $\mu(D)=\mu(M_G(T))>a\geq P^2$. The anticomplete pair $(T,D)$ contradicts the choice of $(S,T)$. Hence $\mu(M_G(T))\leq a$, and by Observation~\ref{L-zero2}, $\mu(T\cup M_G(T))=\max\{\mu(T),\mu(M_G(T))\}=a$.

Let $E_S=\{x\in N_G(T):x\text{ is complete to }S\}$ and $E_T=\{x\in N_G(T):x\text{ is complete to }T\}$. For $x\in N_G(T)$, since $T\in\mathcal C(G[M_G(S)])$, we have $x\in N_G(S)$. Thus $x$ has a neighbor in each of $S$ and $T$. By Lemma~\ref{L-mixed}, $x$ is complete to $S$ or to $T$, and this implies $N_G(T)=E_S\cup E_T$. Applying Observation~\ref{L-zeor3} to the complete pairs $(E_S,S)$ and $(E_T,T)$ gives $\mu(E_S)<\Phi(P^2)=(1-P)^2$ and $\mu(E_T)<\Phi(a)=(1-\sqrt a)^2$. Since $\mu(T\cup M_G(T))=a$, $1=\mu(G)\leq\mu(T\cup M_G(T))+\mu(E_S)+\mu(E_T) <a+(1-\sqrt a)^2+(1-P)^2$. On the other hand, since $P^2\leq a\leq t$ and $1-h<P\leq\sqrt a\leq h$, $h^2+(1-h)^2-\bigl(a+(1-\sqrt a)^2\bigr) =2(h^2-a)-2(h-\sqrt a) =2(h-\sqrt a)(h+\sqrt a-1)\geq0$. By Lemma~\ref{L-large}, $t+(1-h)^2+(1-P)^2=1$, and so we have $1<a+(1-\sqrt a)^2+(1-P)^2 \leq t+(1-h)^2+(1-P)^2=1$, a contradiction.
\end{proof}

\begin{lemma}\label{L-absorption}
Let $A=\{x\in N_G(v):\mu(M_B(x))<P^2\}$. Then $A\ne\emptyset$ and $\mu(A)\geq 1-t$.
\end{lemma}

\begin{proof}
We first prove the following claim.
\begin{claim}\label{C-large-homogeneous}
For every homogeneous set $D$ of $G[B]$ with $\mu(D)\geq P^2$, we have that $\mu(M_G(D))<P^2, t=\mu(D)+\mu(N_B(D))$, and $\mu(N_B(D))<P^2$.
\end{claim}

\begin{proof}
By Lemma~\ref{L-pair}, applied to $(D,M_G(D))$, we have $\mu(M_G(D))<P^2$. Since $D$ is a homogeneous set of $G[B]$, it is complete to $N_B(D)$ and anticomplete to $M_B(D)$, and $B=D\cup M_B(D)\cup N_B(D)$. As $\mu(M_B(D))\leq\mu(M_G(D))<P^2\leq\mu(D)$, $\mu(D\cup M_B(D))=\mu(D)$. By Observation~\ref{L-zero2}, we obtain $\mu(D)+\mu(N_B(D))=\mu(D\cup N_B(D))\leq \mu(B)=t \leq\mu(D\cup M_B(D))+\mu(N_B(D))=\mu(D)+\mu(N_B(D))$. Thus $t=\mu(D)+\mu(N_B(D))$.

Suppose $\mu(N_B(D))\geq P^2$. Let $s=\sqrt{\mu(D)}$. So $s\geq P$ and $\sqrt{\mu(N_B(D))}\geq P$. By Observation~\ref{L-zero2}, $s+\sqrt{\mu(N_B(D))}<1$. Hence $P\leq s<1-P$, and $\mu(N_B(D))<(1-s)^2$. Moreover, $P^2+(1-P)^2-\bigl(s^2+(1-s)^2\bigr) =2(s-P)(1-P-s)\geq0$. It follows that $t=s^2+\mu(N_B(D))<s^2+(1-s)^2\leq P^2+(1-P)^2$, contrary to (\ref{e-3}).
\end{proof}

Since $B$ is a homogeneous set of $G[B]$ and $\mu(B)=t>P>P^2$ by (\ref{e-3}), we can choose a minimal homogeneous set $K$ of $G[B]$ with $\mu(K)\geq P^2$.

\begin{claim}\label{C-K-contained}
If $D$ is a homogeneous set of $G[B]$ with $\mu(D)\geq P^2$, then $K\subseteq D$.
\end{claim}

\begin{proof}
Suppose $K\setminus D\ne\emptyset$. By the minimality of $K$, $D\not\subsetneq K$, so $D\setminus K\ne\emptyset$. Choose $y\in D\setminus K$. Since $K$ is a homogeneous set of $G[B]$, $y$ is complete or anticomplete to $K$. Since $D$ is also a homogeneous set, each $x\in K\setminus D$ is complete to $D$ if $x\sim y$, and anticomplete to $D$ if $x\not\sim y$.
Hence $K\setminus D\subseteq N_B(D)$ or $K\setminus D\subseteq M_B(D)$. By Claim~\ref{C-large-homogeneous}, $\mu(K\setminus D)\leq\max\{\mu(N_B(D)),\mu(M_B(D))\}<P^2$. Since $\mu(K)\geq P^2$, we have $K\cap D\ne\emptyset$. Every vertex in $B\setminus(K\cap D)$ belongs to $(B\setminus K)\cup(B\setminus D)$ and is therefore pure to $K\cap D$. Thus $K\cap D$ is a homogeneous set of $G[B]$. As $K\cap D\subsetneq K$, the minimality of $K$ gives $\mu(K\cap D)<P^2$.

If $K\setminus D$ is anticomplete to $D$, then by Observation~\ref{L-zero2}, $P^2\leq\mu(K)=\max\{\mu(K\setminus D),\mu(K\cap D)\}<P^2$, a contradiction. Thus $K\setminus D$ is complete to $D$. Since $K$ is complete to $N_B(K)$, the sets $K\setminus D$, $K\cap D$ and $N_B(K)$ are pairwise disjoint and pairwise complete. By Claim~\ref{C-large-homogeneous}, $\mu(N_B(K))<P^2$ and $t=\mu(K)+\mu(N_B(K))$. Since $K\setminus D$ is complete to $K\cap D$, we have $t=\mu(K\setminus D)+\mu(K\cap D)+\mu(N_B(K))$. So $t\leq P\bigl(\sqrt{\mu(K\setminus D)}+\sqrt{\mu(K\cap D)}+\sqrt{\mu(N_B(K))}\bigr)\leq P\bigl(\sigma(K\setminus D)+\sigma(K\cap D)+\sigma(N_B(K))\bigr)\leq P\sigma(G)<P$ by Observation~\ref{L-zero2}. This contradicts the inequality $t>P$ in (\ref{e-3}).
\end{proof}

\begin{claim}\label{C-K-colors}
$\mu(V(G)\setminus A)\leq t$.
\end{claim}

\begin{proof}
Let $x\in N_G(v)\setminus A$. By the definition of $A$ and Observation~\ref{L-zero2}, there exists $D\in\mathcal C(G[M_B(x)])$ with $\mu(D)\geq P^2$. By Lemma~\ref{L-comparison}, $D$ is a homogeneous set of $G[B]$. By Claim~\ref{C-K-contained}, $K\subseteq D\subseteq M_B(x)$, and hence $x$ is anticomplete to $K$. Thus $N_G(v)\setminus A\subseteq M_G(K)$ and $\{v\}\cup M_B(K)\subseteq M_G(K)$. Since $B=K\cup N_B(K)\cup M_B(K)$, we have $V(G)\setminus A\subseteq K\cup N_B(K)\cup M_G(K)$. By Claim~\ref{C-large-homogeneous}, $\mu(M_G(K))<P^2\leq\mu(K)$. Hence $\mu(K\cup M_G(K))=\max\{\mu(K),\mu(M_G(K))\}=\mu(K)$. By Observation~\ref{L-zero2} and Claim~\ref{C-large-homogeneous}, $\mu(V(G)\setminus A)\leq\mu(K\cup M_G(K))+\mu(N_B(K)) =\mu(K)+\mu(N_B(K))=t$.
\end{proof}

By Observation~\ref{L-zero2} and Claim~\ref{C-K-colors}, $1=\mu(G)\leq\mu(V(G)\setminus A)+\mu(A)\leq t+\mu(A)$. Since $t<1$, we have $\mu(A)\geq1-t>0$, so $A\ne\emptyset$.
\end{proof}

Fix the set $A$ as in Lemma~\ref{L-absorption} for the rest of the proof. Thus $\mu(A)\geq1-t>0$ and $\mu(M_B(x))<P^2$ for every $x\in A$.

\begin{lemma}\label{L-clusters}
Let $H$ be a graph and $M_1,\ldots,M_k\subseteq V(H)$ such that every member of $\mathcal C(H[M_i])$ is a homogeneous set of $H$ for each $i\in\{1,\ldots,k\}$. Then $\bigcup_{i=1}^k M_i$ has a partition $\mathcal D$ satisfying the following properties. For each $D\in\mathcal D$, let $I(D)=\{i\in\{1,\ldots,k\}:D\cap M_i\ne\emptyset\}$.
\begin{enumerate}[label=\textup{(\roman*)}]
\item For every $D\in\mathcal D$, $H[D]$ is connected and $D$ is a homogeneous set of $H$.
\item If distinct $D,D'\in\mathcal D$ are complete to each other, then $I(D)\cap I(D')=\emptyset$.
\item For every $D\in\mathcal D$ and every $C\in\mathcal C(\overline{H[D]})$, there exists $i\in I(D)$ such that $C\subseteq M_i$.
\end{enumerate}
\end{lemma}

\begin{proof}
Let $R=\bigcup_{i=1}^k\mathcal C(H[M_i])$, and construct a graph $H^*$ with vertex set $V(H^*)=R$ and edge set $E(H^*)=\{CC':C,C'\in R,\ C\ne C',\ C\cap C'\ne\emptyset\}$. Let $\mathcal D=\left\{\bigcup_{C\in X}C:X\in\mathcal C(H^*)\right\}$. We have $\bigcup_{D\in\mathcal D}D=\bigcup_{C\in R}C=\bigcup_{i=1}^k M_i$. For distinct $X,Y\in\mathcal C(H^*)$, there are no edges of $H^*$ between $X$ and $Y$. Thus $C\cap C'=\emptyset$ for every $C\in X$ and $C'\in Y$, and consequently $\left(\bigcup_{C\in X}C\right)\cap \left(\bigcup_{C'\in Y}C'\right)=\emptyset$. Therefore $\mathcal D$ is a partition of $\bigcup_{i=1}^k M_i$. Also, by construction, every $C\in R$ is contained in a unique $D\in\mathcal D$.
\begin{claim}\label{C-union-connected}
If $\emptyset\ne X\subseteq R$ and $H^*[X]$ is connected, then $\bigcup_{C\in X}C$ is a connected homogeneous set of $H$.
\end{claim}

\begin{proof}
Since $H^*[X]$ is connected and $H[C]$ is connected for every $C\in X$, the graph $H[\bigcup_{C\in X}C]$ is connected. Let $x\in V(H)\setminus\bigcup_{C\in X}C$. Since each $C\in X$ is a homogeneous set of $H$, $x$ is complete or anticomplete to $C$. For $C,C'\in X$ with $C\cap C'\ne\emptyset$, choose $y\in C\cap C'$. The vertex $x$ is complete to $C$ if and only if $x\sim y$, which holds if and only if $x$ is complete to $C'$. Since $H^*[X]$ is connected, $x$ is complete to every member of $X$ or anticomplete to every member of $X$. Hence $x$ is pure to $\bigcup_{C\in X}C$, and so $\bigcup_{C\in X}C$ is a homogeneous set of $H$.
\end{proof}

By Claim~\ref{C-union-connected}, assertion (i) holds. For (ii), let $D,D'\in\mathcal D$ be distinct and complete to each other. Suppose $i\in I(D)\cap I(D')$. Choose $x\in D\cap M_i$ and $y\in D'\cap M_i$. Since $x\sim y$, there exists $C\in\mathcal C(H[M_i])$ with $x,y\in C$. By the construction of $\mathcal D$, there is $D''\in \mathcal{D}$ such that $C\subseteq D''$ and $D''$ is different from $D$ and $D'$. But $D''\cap D\ne\emptyset$ and $D''\cap D'\ne\emptyset$, a contradiction. Hence $I(D)\cap I(D')=\emptyset$.

We now prove (iii). Fix $D\in\mathcal D$ and let $X\in\mathcal C(H^*)$ be such that $D=\bigcup_{C\in X}C$. Since $H^*[X]$ is connected, write $X=\{D_1,\ldots,D_p\}$ so that, for $U_j=\bigcup_{r=1}^j D_r$ $(1\leq j\leq p)$, $D_j\cap U_{j-1}\ne\emptyset$ for $2\leq j\leq p$ and $U_p=D$. By Claim~\ref{C-union-connected}, each $U_j$ is a connected homogeneous set of $H$.

\begin{claim}\label{C-complement-components}
For each $j\in\{1,\ldots,p\}$ and each $C\in\mathcal C(\overline{H[U_j]})$, there exists $i\in\{1,\ldots,k\}$ such that $C\subseteq M_i$.
\end{claim}

\begin{proof}
We proceed by induction on $j$. For $j=1$, $U_1=D_1\in R$, so $U_1\subseteq M_i$ for some $i$. Hence $C\subseteq U_1\subseteq M_i$ for every $C\in\mathcal C(\overline{H[U_1]})$.

Let $2\leq j\leq p$, and assume that every $C\in\mathcal C(\overline{H[U_{j-1}]})$ is contained in some $M_i$. We prove the assertion for $U_j=U_{j-1}\cup D_j$. If $U_{j-1}\subseteq D_j$, then $U_j=D_j\subseteq M_i$ for some $i$. If $D_j\subseteq U_{j-1}$, then $U_j=U_{j-1}$ and the assertion follows from the induction hypothesis.

We may therefore assume $U_{j-1}\setminus D_j\ne\emptyset$ and $D_j\setminus U_{j-1}\ne\emptyset$. Since $U_{j-1}\cap D_j\ne\emptyset$ and $H[U_{j-1}]$ is connected, there exist $x\in U_{j-1}\setminus D_j$ and $y\in U_{j-1}\cap D_j$ with $x\sim y$. Since $D_j$ is a homogeneous set of $H$, $x$ is complete to $D_j$. In particular, for every $b\in D_j\setminus U_{j-1}$, $b\sim x$. Since $U_{j-1}$ is a homogeneous set of $H$, $b$ is complete to $U_{j-1}$. Thus $U_{j-1}$ is complete to $D_j\setminus U_{j-1}$.
Consequently, there are no edges between $U_{j-1}$ and $D_j\setminus U_{j-1}$ in $\overline{H[U_j]}$, and $\mathcal C(\overline{H[U_j]}) =\mathcal C(\overline{H[U_{j-1}]})\cup \mathcal C(\overline{H[D_j\setminus U_{j-1}]})$. For $C\in\mathcal C(\overline{H[U_{j-1}]})$, the assertion follows from the induction hypothesis. For $C\in\mathcal C(\overline{H[D_j\setminus U_{j-1}]})$, we have $C\subseteq D_j\subseteq M_i$ for some $i$, since $D_j\in R$. This completes the induction.
\end{proof}

By Claim~\ref{C-complement-components} and $U_p=D$, every $C\in\mathcal C(\overline{H[D]})$ is contained in some $M_i$. Since $\emptyset\ne C\subseteq D\cap M_i$, we have $i\in I(D)$. Thus (iii) holds.
\end{proof}

We next use Lemma~\ref{L-clusters} to define two weight functions on a smaller induced subgraph of $G$. In the next lemma, $n_i$ is the number of colors reserved for the parts $D$ with $i\in I(D)$. Indeed, the parts $D$ are homogeneous sets by Lemma~\ref{L-clusters}(i), so two distinct $D$ and $D'$ are complete or anticomplete to each other.

\begin{lemma}\label{L-allocation}
Let $\emptyset\ne T\subsetneq V(G)$ and $\{v_1,\ldots,v_k\}\in\mathcal Q(G\setminus T)$. For each $i\in\{1,\ldots,k\}$, let $M_i=M_T(v_i)$, and suppose that every $D\in\mathcal C(G[M_i])$ is a homogeneous set of $G[T]$. Let $\lambda\in(0,1)$, and suppose that $\mu(M_i)\leq\lambda^2$ for each $i$. Let $x_1,\ldots,x_k$ be real numbers, $n_1,\ldots,n_k$ be integers, and let $\alpha>1$. Suppose that $0\leq x_i\leq\sqrt{w(v_i)/\chi}$ and $n_i\geq\chi\alpha\lambda x_i$ for $1\leq i\leq k$. Let $z=\sum_{i=1}^k x_i$ and $C=\alpha^2/(4(\alpha-1))$. Then $\mu(T)\leq C(1-z)^2+\frac1\chi\sum_{i=1}^k n_i$.
\end{lemma}

\begin{proof}
Since $\{v_1,\ldots,v_k\}$ is a clique, we have $0\leq z\leq\chi^{-1/2}\sum_{i=1}^k\sqrt{w(v_i)}\leq\sigma(G)<1$. Also, $C-1=(\alpha^2-4(\alpha-1))/(4(\alpha-1))=(\alpha-2)^2/(4(\alpha-1))\geq0$. Apply Lemma~\ref{L-clusters} to $G[T]$ and $M_1,\ldots,M_k$, and let $\mathcal D$ be the resulting partition of $\bigcup_{i=1}^k M_i$. For each $D\in\mathcal D$, let $I(D)$ be defined as in Lemma~\ref{L-clusters}. Let $T_0=T\setminus\bigcup_{i=1}^k M_i$. For each $D\in\mathcal D$, choose $d_D\in D$, and let $J=G[T_0\cup\{d_D:D\in\mathcal D\}]$. Since $V(J)\subseteq T\subsetneq V(G)$, $|V(J)|<|V(G)|$ and $J$ is $(P_5,C_5)$-free. Define $w_1:V(J)\to\mathbb Z_{\geq0}$ by
\begin{equation}\label{eq-weight-one}
 w_1(x)=\begin{cases}
 w(x),&x\in T_0,\\
 \chi_w(D),&x=d_D\text{ for some }D\in\mathcal D.
 \end{cases}
\end{equation}

It is certain that
\begin{equation}\label{e-4}
	\chi_w(T)\leq\chi_{w_1}(J).
\end{equation}

 Let $S_1,\ldots,S_k$ be pairwise disjoint sets of colors with $|S_i|=n_i$ for $1\leq i\leq k$. For each $D\in\mathcal D$, choose $S_D\subseteq\bigcup_{i\in I(D)}S_i$ with $|S_D|=\min\{w_1(d_D),\sum_{i\in I(D)}n_i\}$. Set $\phi_0(x)=\emptyset$ for $x\in T_0$ and $\phi_0(d_D)=S_D$ for $D\in\mathcal D$. If $d_D\sim d_{D'}$, then $D$ is complete to $D'$, so $I(D)\cap I(D')=\emptyset$ by Lemma~\ref{L-clusters}(ii). Hence $\phi_0(d_D)\cap \phi_0(d_{D'})=\emptyset$. It follows that $\phi_0(x)\cap \phi_0(y)=\emptyset$ for each $xy\in E(J)$. Define $w_2:V(J)\to\mathbb Z_{\geq0}$ by
\begin{equation}\label{eq-weight-two}
 w_2(x)=\begin{cases}
 w_1(x),&x\in T_0,\\[2pt]
 w_1(d_D)-|\phi_0(d_D)|,&x=d_D\text{ for some }D\in\mathcal D.
 \end{cases}
\end{equation}
Thus $|\phi_0(x)|=w_1(x)-w_2(x)$ for all $x\in V(J)$. Therefore
\begin{equation}\label{e-5}
	\mbox{$\chi_{w_1}(J)\leq\chi_{w_2}(J)+\sum_{i=1}^k n_i$.}
\end{equation}

\begin{claim}\label{C-individual-weight-two}
For every $D\in\mathcal D$ with $w_2(d_D)>0$, we have $\sqrt{w_2(d_D)/\chi}\leq\sqrt C(\sigma(D)-\sum_{i\in I(D)}x_i)$.
\end{claim}

\begin{proof}
Let $s=\sigma(D)$ and $r=\sum_{i\in I(D)}x_i$. Since $D$ is nonempty and every vertex in $G$ has positive weight, $s>0$. Also, $r\geq0$. Suppose $\mathcal C(\overline{G[D]})=\{D_1,\ldots,D_\ell\}$. By Lemma~\ref{L-clusters}(iii), for each $j\in\{1,\ldots,\ell\}$ there exists $i\in I(D)$ with $D_j\subseteq M_i$. Hence $\mu(D_j)\leq\mu(M_i)\leq\lambda^2$. Since $D_j\subseteq T\subsetneq V(G)$, by the minimality bounds from Section~\ref{sec:counterexample}, $\sqrt{\mu(D_j)}\leq\sigma(D_j)$ and therefore $\mu(D_j)\leq\lambda\sqrt{\mu(D_j)}\leq\lambda\sigma(D_j)$. The sets $D_1,\ldots,D_\ell$ are pairwise disjoint and pairwise complete in $G$, and $D=\bigcup_{j=1}^\ell D_j$. By Observation~\ref{L-zero2}, $\mu(D)=\sum_{j=1}^\ell\mu(D_j)\leq\lambda\sum_{j=1}^\ell\sigma(D_j)=\lambda\sigma(D)=\lambda s$. Also, $\mu(D)\leq\sigma(D)^2=s^2$. Let $q=\mu(D)/s$. Thus $0<q\leq\min\{\lambda,s\}$ and $\mu(D)=qs$.

Since $w_2(d_D)>0$, by \eqref{eq-weight-one} and~\eqref{eq-weight-two}, $w_2(d_D)/\chi=(\chi_w(D)-\sum_{i\in I(D)}n_i)/\chi\leq \mu(D)-\alpha\lambda\sum_{i\in I(D)}x_i=qs-\alpha\lambda r$. Since $q\leq\lambda$ and $\alpha r\geq0$, we have $qs-\alpha\lambda r\leq qs-\alpha qr=q(s-\alpha r)$. As $q>0$ and $\alpha>1$, we obtain $s>\alpha r\geq r$. Since $q\leq s$, it follows that $w_2(d_D)/\chi\leq q(s-\alpha r)\leq s(s-\alpha r)$.

By the definition of $C$, $4(\alpha-1)(C(s-r)^2-s(s-\alpha r))=\alpha^2(s-r)^2-4(\alpha-1)s(s-\alpha r)=((\alpha-2)s+\alpha r)^2\geq0$. Since $\alpha-1>0$, we have $0<w_2(d_D)/\chi\leq s(s-\alpha r)\leq C(s-r)^2$. As $s-r>0$, taking square roots gives $\sqrt{w_2(d_D)/\chi}\leq\sqrt C(s-r)=\sqrt C(\sigma(D)-\sum_{i\in I(D)}x_i)$.
\end{proof}

\begin{claim}\label{C-L-weight-two}
$L(J,w_2)\leq\sqrt{\chi C}(1-z)$.
\end{claim}

\begin{proof}
Let $Q\in\mathcal Q(J)$ be such that $w_2(x)>0$ for every $x\in Q$. Let $Q_0=Q\cap T_0$, $\mathcal F=\{D\in\mathcal D:d_D\in Q\}$ and $I_0=\{1,\ldots,k\}\setminus\bigcup_{D\in\mathcal F}I(D)$. Then $Q=Q_0\cup\{d_D:D\in\mathcal F\}$. Since $Q$ is a clique and each $D\in\mathcal D$ is a homogeneous set of $G[T]$, $Q_0$ is complete to each $D\in\mathcal F$, and the members of $\mathcal F$ are pairwise complete. By Lemma~\ref{L-clusters}(ii), $I(D)\cap I(D')=\emptyset$ for distinct $D,D'\in\mathcal F$. Since $Q_0\subseteq T_0$, $Q_0\cap M_i=\emptyset$ for each $i$. Also, $D\cap M_i=\emptyset$ for each $i\in I_0$ and $D\in\mathcal F$ by the definition of $I_0$. As $M_i=M_T(v_i)$, each $v_i$ with $i\in I_0$ is complete to $Q_0$ and to every $D\in\mathcal F$.

For each $D\in\mathcal F$, choose $Q_D\in\mathcal Q(G[D])$ with $L(D,w)=\sum_{x\in Q_D}\sqrt{w(x)}$. Therefore $Q^*=Q_0\cup\bigcup_{D\in\mathcal F}Q_D\cup\{v_i:i\in I_0\}$ is a clique of $G$. Since $x_i\leq\sqrt{w(v_i)/\chi}$, we have $\sigma(Q_0)+\sum_{D\in\mathcal F}\sigma(D)+\sum_{i\in I_0}x_i\leq\sigma(Q^*)=\chi^{-1/2}\sum_{x\in Q^*}\sqrt{w(x)}\leq\sigma(G)<1$. The sets $I(D)$ for $D\in\mathcal F$ are pairwise disjoint, so $\sum_{i\in I_0}x_i=z-\sum_{D\in\mathcal F}\sum_{i\in I(D)}x_i$. Thus $\sigma(Q_0)+\sum_{D\in\mathcal F}(\sigma(D)-\sum_{i\in I(D)}x_i)\leq1-z$.

For $x\in Q_0$, $w_2(x)=w(x)$ by~\eqref{eq-weight-two}. Since $Q_0$ is a clique, $\sum_{x\in Q_0}\sqrt{w_2(x)/\chi}=\sigma(Q_0)$. Hence $\sum_{x\in Q}\sqrt{w_2(x)/\chi}=\sigma(Q_0)+\sum_{D\in\mathcal F}\sqrt{w_2(d_D)/\chi}$. By Claim~\ref{C-individual-weight-two} and $C\geq1$,

\[
\begin{aligned}
	\sum_{x\in Q}\sqrt{w_2(x)/\chi}&\leq\sigma(Q_0)+\sqrt C\sum_{D\in\mathcal F}(\sigma(D)-\sum_{i\in I(D)}x_i)\\
	&\leq \sqrt C(\sigma(Q_0)+\sum_{D\in\mathcal F}(\sigma(D)-\sum_{i\in I(D)}x_i))\\
	&\leq \sqrt C(1-z).
\end{aligned}
\]

For every $Q'\in\mathcal Q(J)$, the set $Q'\cap\{x\in V(J):w_2(x)>0\}$ is a clique with the same sum of square roots of the weights as $Q'$. Therefore $L(J,w_2)\leq\sqrt{\chi C}(1-z)$.
\end{proof}

Since $|V(J)|<|V(G)|$, by the minimality of $(G,w)$ and Claim~\ref{C-L-weight-two}, we have $\chi_{w_2}(J)\leq L(J,w_2)^2\leq\chi C(1-z)^2$. By (\ref{e-4}) and (\ref{e-5}), $\chi_w(T)\leq\chi_{w_1}(J)\leq\chi_{w_2}(J)+\sum_{i=1}^k n_i\leq\chi C(1-z)^2+\sum_{i=1}^k n_i$. Dividing by $\chi$, we obtain the required inequality.
\end{proof}

\medskip

\begin{proof}[\bf Proof of Theorem~\ref{T-weighted}]
Recall that $A,B,t,h,P,\eta $ have been fixed. By Lemma~\ref{L-absorption}, $\mu(A)\geq1-t$. Let
$$y=\sqrt{1-t},\qquad\delta=1/\sqrt\chi,\qquad z=\sigma(A).$$
Since $\chi>25$, $\delta<1/5$. Since $t\chi=\chi_w(B)$ is an integer and $t<1$, we have $t\chi\leq\chi-1$. Thus $y^2=1-t\geq1/\chi=\delta^2$. By the minimality bounds from Section~\ref{sec:counterexample}, $y^2=1-t\leq\mu(A)\leq z^2$, and $z=\sigma(A)\leq\sigma(G)<1$. By Lemma~\ref{L-large}, $z>(1-P)^2/P$. Therefore
\begin{equation}\label{e-6}
	\mbox{$z>(1-P)^2/P$, $\delta<1/5$, and $0<\delta\leq y\leq z<1$.}
\end{equation}

Choose a clique $Q=\{v_1,\ldots,v_k\}$ of $G[A]$ with $L(A,w)=\sum_{i=1}^k\sqrt{w(v_i)}$, and let $x_i=\sqrt{w(v_i)/\chi}$ for $1\leq i\leq k$. Since $w(v_i)\geq1$, we have $x_i\geq1/\sqrt\chi=\delta$. Hence $z=L(A,w)/\sqrt\chi=\sum_{i=1}^k x_i\geq k\delta$, and therefore
\begin{equation}\label{e-11}
	\mbox{$k/\chi=k\delta^2\leq\delta z$.}
\end{equation}

 Let $\rho=h(1-h)/(h-P)$. By (\ref{e-3}), $h-P=2h\eta (1-\eta )>0$. Since $P>0$ and $h<1$, $0<h-P<h<1$. Thus $\rho=\frac{h}{h-P}(1-h)>1-h>0$. Since $1-h=2h\eta ^2$ by (\ref{e-3}), we have $1=h(1+2\eta ^2)$ and $1+h=2h(1+\eta ^2)$. Since $t=h^2$, we have $y^2=1-t=(1-h)(1+h)$. So $y^2=2h\eta ^2\cdot2h(1+\eta ^2)=4h^2\eta ^2(1+\eta ^2)$. As $h,\eta >0$, we obtain $y=2h\eta \sqrt{1+\eta ^2}$. Consequently,
 $\rho=\frac{h\cdot2h\eta ^2}{2h\eta (1-\eta )}=\frac{h\eta }{1-\eta }=\frac{\eta }{(1-\eta )(1+2\eta ^2)}$. Moreover, $\rho/y=\frac{h\eta }{(1-\eta )2h\eta \sqrt{1+\eta ^2}}=\frac1{2(1-\eta )\sqrt{1+\eta ^2}}$, and $(h-P)/y=\frac{2h\eta (1-\eta )}{2h\eta \sqrt{1+\eta ^2}}=\frac{1-\eta }{\sqrt{1+\eta ^2}}$. Therefore,
 \begin{equation}\label{e-7}
 	\rho=\frac{\eta }{(1-\eta )(1+2\eta ^2)},\qquad\rho/y=\frac1{2(1-\eta )\sqrt{1+\eta ^2}},\qquad(h-P)/y=\frac{1-\eta }{\sqrt{1+\eta ^2}}.
 \end{equation}
Let $g_1(x)=x/((1-x)(1+2x^2))$ for $0\leq x\leq2/5$. We have $g_1'(x)=\frac{1-2x^2+4x^3}{(1-x)^2(1+2x^2)^2}>0$, so $g_1$ is strictly increasing on $[0,2/5]$. By (\ref{e-3}), $0<\eta <2/5$, and so $\rho=g_1(\eta )<g_1(2/5)<18/35$. Also, since $1-\eta >3/5$ and $\sqrt{1+\eta ^2}<6/5$, $(h-P)/y=\frac{1-\eta }{\sqrt{1+\eta ^2}}>1/2$. We have therefore shown that
\begin{equation}\label{e-8}
\mbox{$1-h<\rho<18/35$ and $h-P>y/2$.}
\end{equation}

Let $\alpha=2h/(2h-1+\rho)$. By (\ref{e-8}), $0<h=2h-1+(1-h)<2h-1+\rho<2h$, so $1<\alpha<2$. By (\ref{e-2}), $h<1$. Since $\rho<18/35$, we obtain $\alpha-1=\frac{1-\rho}{2h-1+\rho}>3/10$.

Let $C=\alpha^2/(4(\alpha-1))$. Clearly, $C-1=(\alpha-2)^2/(4(\alpha-1))\geq0$, and so $C\geq1$. Since $\alpha-1>3/10$, $P>2/5$ by (\ref{e-2}), and $h-P>y/2$ by (\ref{e-8}), we have $4(\alpha-1)P(h-P)>6y/25$. Moreover, by (\ref{e-6}), $6y/25>\delta y\geq\delta^2=1/\chi$. In particular,
\begin{equation}\label{e-9}
	4(\alpha-1)P(h-P)>1/\chi.
\end{equation}

Define $F(s)=C(1-s)^2+\alpha Ps$ for $s\in\mathbb R$.

\begin{claim}\label{C-F}
$F(\rho)=t$, and $F(s)<t$ whenever $\rho<s\leq\rho+1/(\chi\alpha P)$.
\end{claim}

\begin{proof}
By the definitions of $\alpha$ and $C$, we have $2C(1-\rho)=\frac{\alpha^2(1-\rho)}{2(\alpha-1)}=\frac{\alpha^2(2h-1+\rho)}2=\frac{\alpha^2}{2}\cdot\frac{2h}{\alpha}=\alpha h$. By the definition of $\rho$ (notice that $\rho=h(1-h)/(h-P)$), $(h-P)\rho=h(1-h)$, so $P\rho=h\rho-h(1-h)$. Since $2C(1-\rho)=\alpha h$, $F(\rho)=C(1-\rho)^2+\alpha P\rho=\alpha h(1-\rho)/2+\alpha P\rho$. Substituting for $P\rho$, we obtain $F(\rho)=\alpha\bigl(h(1-\rho)/2+h\rho-h(1-h)\bigr)=\frac{\alpha h}2(2h-1+\rho)=h^2=t$.

For any real number $r$, we have $F(\rho+r)=C(1-\rho-r)^2+\alpha P(\rho+r)=C(1-\rho)^2+\alpha P\rho-2C(1-\rho)r+\alpha Pr+Cr^2$. Since $2C(1-\rho)=\alpha h$, $F(\rho+r)=F(\rho)-\alpha hr+\alpha Pr+Cr^2=t-\alpha(h-P)r+Cr^2$. By (\ref{e-9}), $C/(\chi\alpha P)=\frac{\alpha}{4\chi(\alpha-1)P}<\alpha(h-P)$. Let $\rho<s\leq\rho+1/(\chi\alpha P)$, and let $r=s-\rho$. Then $0<r\leq1/(\chi\alpha P)$ and $F(s)-t=r\bigl(Cr-\alpha(h-P)\bigr)\leq r\bigl(C/(\chi\alpha P)-\alpha(h-P)\bigr)<0$. Therefore $F(s)<t$.
\end{proof}

We will apply Lemma~\ref{L-allocation} to $T=B$, the clique $Q$, and $\lambda=P$. Indeed, by (\ref{e-2}) and Lemma~\ref{L-absorption}, $19/25<h<1$, $2/5<P<1$, and $\mu(M_B(v_i))<P^2$ for every $i$. Also, $Q\subseteq A\subseteq N_G(v)$, so by Lemma~\ref{L-comparison}, every member of $\mathcal C(G[M_B(v_i)])$ is a homogeneous set of $G[B]$. For each $i\in \{1,\cdots,k\}$, we write $M_i$ as $M_B(v_i)$.

\begin{claim}\label{C-floors}
$\sum_{i=1}^k\lfloor\chi\alpha P x_i\rfloor\leq\chi\alpha P\rho$.
\end{claim}

\begin{proof}
For $1\leq i\leq k$, let $n_i=\lfloor\chi\alpha P x_i\rfloor$. Suppose $\sum_{i=1}^k n_i>\chi\alpha P\rho$. Since each $n_i$ is a nonnegative integer, $\sum_{i=1}^k n_i\geq N$, where $N=\lfloor\chi\alpha P\rho\rfloor+1$. Let $a_0=0$ and $a_i=\sum_{j=1}^i n_j$ for $1\leq i\leq k$. For each $i\in\{1,\ldots,k\}$, let $m_i=\min\{a_i,N\}-\min\{a_{i-1},N\}$. As $a_i=a_{i-1}+n_i$, we have $0\leq m_i\leq n_i$ and $m_i\in\mathbb Z$. Moreover, $\sum_{i=1}^k m_i=\min\{a_k,N\}-\min\{a_0,N\}=N$.

Let $x'_i=m_i/(\chi\alpha P)$ for $1\leq i\leq k$, and let $s=\sum_{i=1}^k x'_i$. Since $0\leq m_i\leq n_i=\lfloor\chi\alpha Px_i\rfloor\leq\chi\alpha Px_i$, we obtain $0\leq x'_i\leq x_i=\sqrt{w(v_i)/\chi}$ and $m_i=\chi\alpha Px'_i$. We apply Lemma~\ref{L-allocation} with $\lambda=P$, the numbers $x'_i$ in place of $x_i$, and $m_i$ in place of $n_i$. Since $\sum_{i=1}^k m_i=\chi\alpha Ps$, by Lemma~\ref{L-allocation}, $t=\mu(B)\leq C(1-s)^2+\chi^{-1}\sum_{i=1}^k m_i=C(1-s)^2+\alpha Ps=F(s)$. On the other hand, $\chi\alpha P\rho<\lfloor\chi\alpha P\rho\rfloor+1=N\leq\chi\alpha P\rho+1$. Since $s=N/(\chi\alpha P)$ and $\chi\alpha P>0$, this yields $\rho<s\leq\rho+1/(\chi\alpha P)$. By Claim~\ref{C-F}, $F(s)<t$, a contradiction.
\end{proof}

For $1\leq i\leq k$, let $n'_i=\lceil\chi\alpha Px_i\rceil$. Since $n'_i\geq\chi\alpha Px_i$, we can apply Lemma~\ref{L-allocation} again, with $\lambda=P$ and the numbers $x_i$ and $n'_i$. For every $i$, $n'_i=\lceil\chi\alpha Px_i\rceil\leq\lfloor\chi\alpha Px_i\rfloor+1$. Thus Claim~\ref{C-floors} gives $\sum_{i=1}^k n'_i\leq\sum_{i=1}^k\lfloor\chi\alpha Px_i\rfloor+k\leq\chi\alpha P\rho+k$. It follows from Lemma~\ref{L-allocation} that $t=\mu(B)\leq C(1-z)^2+\chi^{-1}\sum_{i=1}^k n'_i\leq C(1-z)^2+\alpha P\rho+k/\chi$. By Claim~\ref{C-F}, $t=F(\rho)=C(1-\rho)^2+\alpha P\rho$. By (\ref{e-11}), we obtain
\begin{equation}\label{eq-final-rounding}
 C\bigl((1-\rho)^2-(1-z)^2\bigr)\leq\frac{k}{\chi}\leq\delta z.
\end{equation}

\begin{claim}\label{C-z-rho}
$4\rho/3<z<1$.
\end{claim}
\begin{proof}
By definition, $z=\sigma(A)<1$. First suppose that $h\leq4/5$. Recall that $P=1-\sqrt{2h(1-h)}$ in Lemma~\ref{L-large}. Since $h>19/25$ by (\ref{e-2}), we have $(1-P)^2-8/25=2h(1-h)-8/25=2(4/5-h)(h-1/5)\geq0$. Thus $1-P\geq\sqrt{8/25}>5/9$ and so $P<4/9$. It follows that $z>(1-P)^2/P>\frac{8/25}{4/9}=18/25$ by (\ref{e-6}). By (\ref{e-8}), $4\rho/3<(4/3)(18/35)<z$.

Now suppose that $h>4/5$. By the definition of $\eta $, $\eta ^2=(1-h)/(2h)<\frac{1/5}{8/5}=1/8$, so $0<\eta <1/\sqrt8$. Let $g_2(x)=2(1-x)\sqrt{1+x^2}$. We have $g_2'(x)=\frac{2(-1+x-2x^2)}{\sqrt{1+x^2}}<0$. Thus $g_2$ is strictly decreasing, and $g_2(\eta )>g_2(1/\sqrt8)=2(1-1/(2\sqrt2))\sqrt{9/8}$. Clearly, $g_2(1/\sqrt8)=2(1-1/(2\sqrt2))\cdot3/(2\sqrt2)=3/\sqrt2-3/4>4/3$. Since $\rho/y=1/g_2(\eta )<3/4$ by (\ref{e-7}) and $y\leq z$ by (\ref{e-6}), we obtain $\rho<3y/4\leq3z/4$.
\end{proof}

\begin{claim}\label{C-final-gap}
$(1-\rho)^2-(1-z)^2>z/5$.
\end{claim}

\begin{proof}
Let $f(s)=(1-\rho)^2-(1-s)^2-s/5$. Recall that $0<\rho<18/35$ by (\ref{e-8}). So $f(4\rho/3)=(1-\rho)^2-(1-4\rho/3)^2-4\rho/15=\rho(2/5-7\rho/9)>0$. Also, $f(1)=(1-\rho)^2-1/5>0$. By Claim~\ref{C-z-rho}, $4\rho/3<z<1$. So $f(z)>0$. This proves the claim.
\end{proof}

Finally, by~\eqref{eq-final-rounding}, (\ref{e-6}), Claim~\ref{C-final-gap}, and $C\geq1$,
\[
 \delta z\geq C\bigl((1-\rho)^2-(1-z)^2\bigr)
 \geq(1-\rho)^2-(1-z)^2>\frac z5>\delta z,
\]
a contradiction. This proves Theorem~\ref{T-weighted}.
\end{proof}

\bigskip

\noindent\textbf{Conclusions:} With a more detailed analysis of local structures and a more careful choice of parameters, the quadratic binding function for $(P_5, C_5)$-free graphs can be improved to $C\omega^{11/6}$ for some constant $C$. We retain the bound $\omega^2$ for the sake of readability. In our forthcoming papers, we will combine the levelling technique used by Scott and Seymour in~\cite{SS-odd} with some ideas from this manuscript to show that the class of odd-hole-free graphs has a binding function $2^{4\omega(\log_2{\omega})^2}$ and that the class of short-holed graphs has a binding function $\omega^{O(\log \omega \log\log\log \omega)}$.

\medskip
\noindent\textbf{Declaration of generative AI use}

We first obtained the quartic bound for $(P_5, C_5)$-free graphs by modifying Nguyen's method~\cite{Nguyen}. Our main idea there was to use the private regions of certain covers, where the private region of a member of a cover consists of the vertices that belong to that member and no other member of the cover. We showed that these private regions are pairwise complete and used this fact to control the loss in chromatic number when members of the cover are removed.

Starting from the quartic bound, we used generative AI to explore smaller exponents, and it suggested proving a stronger result for weighted colorings. The key idea of the resulting proof is to replace homogeneous sets by weighted vertices, assign some colors to them in advance, and apply the weighted bound to the remaining weights on a smaller graph. Careful integer rounding then gives the quadratic bound. The authors take full responsibility for the content.


\begin{thebibliography}{99}

\bibitem{BGS} C. Brause, M. Gei{\ss}er, and I. Schiermeyer, Homogeneous sets, clique-separators, critical graphs, and optimal $\chi$-binding functions, Discrete Appl. Math. \textbf{320} (2022), 211--222.


\bibitem{CKS} S. A. Choudum, T. Karthick, and M. A. Shalu, Perfect coloring and linearly $\chi$-bound $P_6$-free graphs, J. Graph Theory \textbf{54} (2007), 293--306.

\bibitem{SPGT} M. Chudnovsky, N. Robertson, P. Seymour, and R. Thomas, The strong perfect graph theorem, Ann. of Math. \textbf{164} (2006), 51--229.

\bibitem{CS} M. Chudnovsky and V. Sivaraman, Perfect divisibility and 2-divisibility, J. Graph Theory \textbf{90} (2019), 54--60.

\bibitem{DXX} W. Dong, B. Xu, and Y. Xu, On the chromatic number of some $P_5$-free graphs, Discrete Math. \textbf{345} (2022), 113004.

\bibitem{ELMM} L. Esperet, L. Lemoine, F. Maffray, and G. Morel, The chromatic number of $\{P_5,K_4\}$-free graphs, Discrete Math. \textbf{313} (2013), 743--754.

\bibitem{FGMT} J. L. Fouquet, V. Giakoumakis, F. Maire, and H. Thuillier, On graphs without $P_5$ and $\overline{P_5}$, Discrete Math. \textbf{146} (1995), 33--44.

\bibitem{GHM} S. Gravier, C. T. Ho\`ang, and F. Maffray, Coloring the hypergraph of maximal cliques of a graph with no long path, Discrete Math. \textbf{272} (2003), 285--290.

\bibitem{Gy75} A. Gy\'{a}rf\'{a}s, On Ramsey covering-numbers, Infinite and Finite Sets, Vol. II, Colloq. Math. Soc. J\'{a}nos Bolyai 10, North-Holland, Amsterdam, 1975, 801--816.

\bibitem{Gyarfas} A. Gy\'arf\'as, Problems from the world surrounding perfect graphs, Zastos. Mat. \textbf{19} (1987), 413--441.

\bibitem{LanZhong} K. Lan and W. Zhong, An improved polynomial $\chi$-bound for $\{P_5,C_5\}$-free graphs, arXiv:2608.05525v1, 2026.

\bibitem{N-1} T. H. Nguyen, On polynomially high-chromatic pure pairs, arXiv:2504.21127v3, 2026.

\bibitem{Nguyen} T. H. Nguyen, Polynomial $\chi$-boundedness for excluding $P_5$, arXiv:2512.24907v4, 2026.

\bibitem{SS-odd} A. Scott and P. Seymour, Induced subgraphs of graphs with large chromatic number. I. Odd holes, J. Combin. Theory Ser. B \textbf{121} (2016), 68--84.

\bibitem{SS-survey} A. Scott and P. Seymour, A survey of $\chi$-boundedness, J. Graph Theory \textbf{95} (2020), 473--504.

    \bibitem{SSS0} A. Scott, P. Seymour, and S. Spirkl, Polynomial bounds for chromatic number II: Excluding a star-forest, J. Graph Theory \textbf{101} (2022), 318--322.

\bibitem{SSS1} A. Scott, P. Seymour, and S. Spirkl, Polynomial bounds for chromatic number III: Excluding a double star, J. Graph Theory \textbf{101} (2022), 323--340.


\bibitem{SSS} A. Scott, P. Seymour, and S. Spirkl, Polynomial bounds for chromatic number. IV: A near-polynomial bound for excluding the five-vertex path, Combinatorica \textbf{43} (2023), 845--852.

\bibitem{Sivaraman2020} V. Sivaraman, 25 interesting problems on $\chi$, talk at New Perspectives in Colouring and Structure, Banff International Research Station, March 2020, Problem~9. \url{https://www.birs.ca/workshops/2020/20w5143/files/Banff2020TalkSivaraman.pdf}.

\bibitem{Sumner} D. P. Sumner, Subtrees of a graph and chromatic number, in: The Theory and Applications of Graphs, John Wiley \& Sons, New York, 1981, pp. 557--576.

\end{thebibliography}
\end{document}